\documentclass[a4paper,11pt]{amsart}

\usepackage{geometry}
\usepackage[T1]{fontenc}
\usepackage{microtype}
\usepackage{amssymb,mathrsfs,amsmath,amsthm}
\usepackage{enumitem}
\usepackage{autobreak}
\allowdisplaybreaks
\usepackage{bm} 

\usepackage{graphicx}
\usepackage{color}
\usepackage{booktabs} 
\usepackage[numbers,sort&compress]{natbib}
\usepackage[hidelinks]{hyperref}
\usepackage{cleveref}

\newtheorem{theorem}{Theorem}[section]
\newtheorem{lemma}{Lemma}[section]
\newtheorem{proposition}{Proposition}[section]

\theoremstyle{definition}
\newtheorem{definition}{Definition}[section]
\theoremstyle{remark}
\newtheorem{remark}{Remark}[section]

\numberwithin{equation}{section}
\numberwithin{figure}{section}

\hypersetup{pdftitle={Necessary and sufficient conditions for global solvability of Hessian quotient inequalities},pdfauthor={Feida Jiang and Jingwen Ji}}

\begin{document}
\title{Necessary and sufficient conditions for global solvability of Hessian quotient inequalities}

\author{Feida Jiang}
\address{School of Mathematics and Shing-Tung Yau Center, Southeast University, Nanjing 211189, P. R. China}
\address{Shanghai Institute for Mathematics and Interdisciplinary Sciences, Shanghai 200433, P. R. China}
\email{jiangfeida@seu.edu.cn}

\author[Jingwen Ji]{Jingwen Ji$^*$}
\address{School of Mathematics and Shing-Tung Yau Center, Southeast University, Nanjing 211189, P. R. China}
\email{jingwen\_ji@seu.edu.cn}
\thanks{$^*$ Corresponding author: Jingwen Ji.}

\date{\today}

\begin{abstract}
We establish a necessary and sufficient condition for the existence of positive entire viscosity solutions of the normalized Hessian quotient inequality $$\left(\frac{\sigma_k(D^2u)}{\sigma_l(D^2u)}\right)^{\frac{1}{k-l}}\geq f(u)\quad\text{in }\mathbb{R}^n,$$ where $1\leq l<k\leq n$.
For a continuous, nonnegative, nondecreasing function $f$, such solutions exist if and only if $\int_1^\infty\mathrm{d}t/f(t)=\infty$. 
This condition extends the Keller--Osserman condition to Hessian quotient inequalities and answers a question by Jiang, Chen and Shi in Remark 2 of [\textit{Electron. Res. Arch.} \textbf{29} (2021), 4075--4086]. The proof combines smooth radial barrier functions constructed from an auxiliary first-order equation with comparison between viscosity subsolutions and classical supersolutions.
\end{abstract}

\maketitle

\section{Introduction}
For $\lambda\in\mathbb{R}^n$, let $\sigma_j(\lambda)$ denote the elementary symmetric polynomial of order $j$, with $\sigma_0=1$, and let
$$
\Gamma_j=\{\lambda\in\mathbb{R}^n:\sigma_i(\lambda)>0,\ 1\leq i\leq j\}.
$$
We write $\sigma_j(X)=\sigma_j(\lambda(X))$ for a real symmetric matrix $X$. For $1\leq l<k\leq n$, define the normalized Hessian quotient
\begin{equation}\label{eq:H-definition-intro}
	H_{k,l}(X)=\left(\frac{\sigma_k(X)}{\sigma_l(X)}\right)^{1/(k-l)},\quad \lambda(X)\in\Gamma_k.
\end{equation}
We study the inequality
\begin{equation}\label{eq:main-inequality}
	H_{k,l}(D^2u)\geq f(u)\quad\text{in }\mathbb{R}^n,
\end{equation}
where
\begin{equation}\label{eq:f-assumptions}
	f\in C(\mathbb{R}),\quad f(t)=0\text{ for }t\leq0,\quad f(t)>0\text{ for }t>0,\quad f\text{ is nondecreasing}.
\end{equation}
Throughout this paper, a viscosity solution of \eqref{eq:main-inequality} means a finite-valued upper semicontinuous viscosity subsolution of $H_{k,l}(D^2u)=f(u)$ that is $k$-admissible in the viscosity sense; see Definition \ref{def:viscosity} and \cite[Section 2]{TrudingerWang1999}. For $u\in C^2(\Omega)$, classical $k$-admissibility requires $\lambda(D^2u(x))\in\Gamma_k$ for every $x\in\Omega$.

In 1957, Keller \cite{Keller1957} and Osserman \cite{Osserman1957} independently proved that, for positive, continuous and nondecreasing $f$, the inequality $\Delta u\geq f(u)$ in $\mathbb{R}^n$ admits an entire classical solution if and only if
\begin{equation}\label{eq:classical-KO}
	\int_1^\infty\left(\int_0^t f(s)\,\mathrm{d}s\right)^{-\frac{1}{2}}\,\mathrm{d}t=\infty.
\end{equation}
This Keller--Osserman condition was extended to quasilinear inequalities $\operatorname{div}(A(|Du|)Du)\geq f(u)$ by Naito and Usami \cite{NaitoUsami1997}, and to fully nonlinear degenerate elliptic inequalities, including gradient-dependent lower-order terms, by Capuzzo Dolcetta, Leoni and Vitolo \cite{CapuzzoLeoniVitolo2014,CapuzzoLeoniVitolo2016}.

In 2010, Ji and Bao \cite{JiBao2010} proved that, under \eqref{eq:f-assumptions}, the $k$-Hessian inequality
\begin{equation}\label{eq:k-Hessian-inequality}
	\sigma_k^{1/k}(D^2u)\geq f(u)\quad\text{in }\mathbb{R}^n,
\end{equation}
admits a positive entire classical $k$-admissible solution if and only if
\begin{equation}\label{eq:Hessian-KO}
	\int_1^\infty\left(\int_0^t f(s)^k\,\mathrm{d}s\right)^{-\frac{1}{k+1}}\,\mathrm{d}t=\infty.
\end{equation}
For further extensions to $p$-$k$-Hessian inequalities and Monge--Amp\`ere type equations, see \cite{BaoFeng2022,ZhangYang2023,YangZhang2023}.
With Li, the authors obtained existence and nonexistence results for $\sigma_k^{1/k}(D^2u+\mu|Du|I)=f(u)$ in different ranges of $\mu$ \cite{JiJiangLi2023}, and a generalized Keller--Osserman condition for $\det^{1/n}(\Delta uI-D^2u)=b(x)f(u)$, including entire large and bounded solutions under suitable assumptions on $b$ \cite{JiangJiLi2025}. The first author, Trudinger and Xu \cite{JiangTrudingerXu2026} developed a unified Cauchy problem approach for $k$-Hessian and $\Pi_k$-Hessian type equations.

Hessian quotient equations have been studied extensively, including Dirichlet problems \cite{CNS1985,Wang1994,Trudinger1995}, curvature estimates \cite{Ivochkina1997}, and regularity and Liouville properties \cite{BaoChenGuanJi2003}.
The first author, together with Chen and Shi \cite[Remark 2]{JiangChenShi2021} asked whether a Keller--Osserman type condition holds for Hessian quotient equations in Euclidean space. 
The quotient does not inherit the radial divergence structure of the individual Hessian operators and remains bounded as the radial second derivative tends to infinity with the positive tangential second derivative fixed; see Remark \ref{rem:full-admissible-range}. These features prevent a direct application of the radial integration and continuation arguments for standard Hessian equations.

Existence and blow-up analysis of the exact radial equation \cite{JiBao2010,JiangTrudingerXu2026} also underlies our companion papers \cite{JiJiangLi2026I,JiJiangLi2026II} on Monge--Amp\`ere and Hessian type equations involving the $(n-1)$-Hessian matrix. Here we adopt a different method, constructing one-dimensional radial barrier functions from quotient estimates and an auxiliary first-order equation without solving the exact radial Hessian quotient equation.

Our main result is as follows.

\begin{theorem}\label{thm:main}
	Let $1\leq l<k\leq n$ and assume condition \eqref{eq:f-assumptions}. Then inequality \eqref{eq:main-inequality} admits a positive entire $k$-admissible viscosity solution if and only if
	\begin{equation}\label{eq:reciprocal}
		\int_1^\infty\frac{\,\mathrm{d}t}{f(t)}=\infty.
	\end{equation}
\end{theorem}

Condition \eqref{eq:reciprocal} provides a new characterization of entire solvability for Hessian quotient inequalities through a reciprocal integral, rather than the primitives of $f$ and $f^k$ appearing in \eqref{eq:classical-KO} and \eqref{eq:Hessian-KO}, respectively. This difference reflects the distinctive radial structure of Hessian quotient operators.
\begin{remark}\label{rem:classical-solvability}
	The equivalence in Theorem \ref{thm:main} also holds for classical solutions. Under condition \eqref{eq:reciprocal}, a solution can be chosen smooth, radial and strictly convex, with any prescribed positive value at the origin.
\end{remark}

The key observation is that, for radial profiles satisfying $\phi''\geq\phi'/r>0$, the quotient in \eqref{eq:H-definition-intro} is bounded above and below by positive multiples of $\phi'/r$, with constants independent of $\phi''/(\phi'/r)$. These bounds yield radial barriers through $\phi'=\beta r g(\phi)$, with suitable $\beta>0$ and smooth approximations $g$ of $f$ from above or below. Separation of variables gives the reciprocal integral in \eqref{eq:reciprocal} without an additional integration of the nonlinearity. When this integral diverges, the upper approximation produces a smooth entire subsolution; when it converges, the lower approximation produces a supersolution blowing up at a finite radius, and comparison excludes positive entire viscosity subsolutions. The construction thus proves both sufficiency and necessity without differentiability assumptions on $f$. Our results concern inequalities and do not address entire solvability of the corresponding equations.

The paper is organized as follows. Section 2 introduces the viscosity framework, constructs radial barrier functions, and establishes the comparison principle.
Section 3 proves Theorem \ref{thm:main}, and Section 4 presents examples comparing our condition with the standard $k$-Hessian condition.

\section{Viscosity subsolutions, radial barrier functions and comparison principle}
The operator $H_{k,l}$ is elliptic on $\Gamma_k$ \cite{CNS1985,Wang1994}. In particular,
\begin{equation}\label{eq:matrix-monotonicity}
	H_{k,l}(X)\leq H_{k,l}(Y)\quad\text{if }\lambda(X),\lambda(Y)\in\Gamma_k\text{ and }Y-X\geq0.
\end{equation}
We use the continuous extension of $H_{k,l}$ defined by $H_{k,l}(X)=0$ whenever $\lambda(X)\in\partial\Gamma_k$.

\begin{definition}[Viscosity solution]\label{def:viscosity}
	For an open set $\Omega\subset\mathbb{R}^n$, a finite upper semicontinuous function $u$ is called a $k$-admissible viscosity subsolution of $H_{k,l}(D^2u)=f(u)$ in $\Omega$ if every $\psi\in C^2(\Omega)$ touching $u$ from above at $x_0\in\Omega$ satisfies $\lambda(D^2\psi(x_0))\in\overline\Gamma_k$ and $H_{k,l}(D^2\psi(x_0))\geq f(u(x_0))$.
	A finite lower semicontinuous function $u$ is called a viscosity supersolution if every $\psi\in C^2(\Omega)$ touching $u$ from below at $x_0\in\Omega$ with $\lambda(D^2\psi(x_0))\in\overline\Gamma_k$ satisfies $H_{k,l}(D^2\psi(x_0))\leq f(u(x_0))$.
	A continuous function is a viscosity solution of the equation $H_{k,l}(D^2u)=f(u)$ if it is both a $k$-admissible viscosity subsolution and a viscosity supersolution.
\end{definition}

For classically $k$-admissible $C^2$ functions, subsolutions, supersolutions and solutions satisfy $H_{k,l}(D^2u)\geq f(u)$, $\leq f(u)$ and $=f(u)$, respectively.

We use $C_n^j=n!/[j!(n-j)!]$ for $0\leq j\leq n$, with $C_n^j=0$ otherwise, and define the constants
\begin{equation}\label{eq:Q-bounds}
	m=k-l,\quad c_{k,l}=\left(\frac{C_n^k}{C_n^l}\right)^{1/m},\quad \text{and}\quad  C_{k,l}=\left(\frac{C_{n-1}^{k-1}}{C_{n-1}^{l-1}}\right)^{1/m}.
\end{equation}

\begin{lemma}[Radial calculation]\label{lem:radial-quotient}
	Let $v(x)=\phi(|x|)$, where $\phi\in C^2[0,R)$ and $\phi'(0)=0$. For $r=|x|>0$ and $1\leq j\leq n$,
	\begin{equation}\label{eq:radial-sigma}
		\sigma_j(D^2v)=\frac{C_n^j}{n}\left(\frac{\phi'}r\right)^{j-1}\left(j\phi''+(n-j)\frac{\phi'}r\right).
	\end{equation}
	If $\phi''\geq\phi'/r>0$, then $v$ is strictly convex and
	\begin{equation}\label{eq:radial-H-factorization}
		c_{k,l}\frac{\phi'}r\leq H_{k,l}(D^2v)<C_{k,l}\frac{\phi'}r.
	\end{equation}
\end{lemma}
\begin{proof}
	Differentiating gives
	$$
	D^2v=\phi''\frac{x\otimes x}{r^2}+\frac{\phi'}r\left(I-\frac{x\otimes x}{r^2}\right).
	$$
	The eigenvalue vector of $D^2v$ is therefore $\lambda(D^2v)=(\phi'',\phi'/r,\cdots,\phi'/r)$.
	Hence
	$$
	\begin{aligned}
		\sigma_j(D^2v)=C_{n-1}^{j-1}\phi''\left(\frac{\phi'}r\right)^{j-1}+C_{n-1}^j\left(\frac{\phi'}r\right)^j=\frac{C_n^j}{n}\left(\frac{\phi'}r\right)^{j-1}\left(j\phi''+(n-j)\frac{\phi'}r\right),
	\end{aligned}
	$$
	which proves \eqref{eq:radial-sigma}. Dividing the identities for $j=k$ and $j=l$ yields
	\begin{equation}\label{eq:intro-factorization}
		H_{k,l}(D^2v)=c_{k,l}\frac{\phi'}r\left(\frac{k\phi''+(n-k)\phi'/r}{l\phi''+(n-l)\phi'/r}\right)^{1/m}.
	\end{equation}
	For $\phi''\geq\phi'/r>0$, we have 
	$$
	1\leq\frac{k\phi''+(n-k)\phi'/r}{l\phi''+(n-l)\phi'/r}<\frac kl.
	$$
	Since $C_{k,l}=c_{k,l}\left(\frac{k}{l}\right)^{1/m}$, this gives \eqref{eq:radial-H-factorization}. The positivity of all eigenvalues ensures the strict convexity of $v$.
\end{proof}

\begin{remark}\label{rem:full-admissible-range}
	For $l=0$, formula \eqref{eq:radial-sigma} shows that $\sigma_k^{1/k}(D^2v)\to\infty$ as $\phi''\to\infty$ with $\phi'/r>0$ fixed. Hence the upper bound in \eqref{eq:radial-H-factorization} is specific to $l\geq1$.
	When $\phi'/r>0$, radial $k$-admissibility is equivalent to $\phi''>-(n-k)\phi'/(kr)$. On this interval, the denominator in \eqref{eq:intro-factorization} is positive and the strict upper bound in \eqref{eq:radial-H-factorization} still holds. The lower bound stated there uses the stronger condition $\phi''\geq\phi'/r$.
\end{remark}

\begin{lemma}\label{lem:regularization}
	Assume \eqref{eq:f-assumptions}. For every $\delta>0$ there is a positive, smooth, nondecreasing function $f^+$ on $(0,+\infty)$ such that
	$$
	f(t)\leq f^+(t)\leq f(t+\delta),\quad t>0.
	$$
	For $a>\delta>0$ there is a positive, smooth, nondecreasing function $f^-$ on $[a,\infty)$ such that
	$$
	f(t-\delta)\leq f^-(t)\leq f(t),\quad t\geq a.
	$$
	If $\int_1^\infty \mathrm{d}t/f(t)$ diverges, then $\int_a^\infty \mathrm{d}t/f^+(t)$ diverges for every $a>0$. If it converges, then $\int_a^\infty \mathrm{d}t/f^-(t)$ converges for $a>\delta$.
\end{lemma}
\begin{proof}
	Choose $\rho_\delta\in C_c^\infty((0,\delta))$, $\rho_\delta\geq0$, with $\int_0^\delta\rho_\delta(s)\, \mathrm{d} s=1$, and set
	$$
	f^+(t)=\int_0^\delta\rho_\delta(s)f(t+s)\,\mathrm{d}s,\quad f^-(t)=\int_0^\delta\rho_\delta(s)f(t-s)\,\mathrm{d}s.
	$$
	Both functions are smooth by convolution. The monotonicity of $f$ yields the stated bounds, positivity, and monotonicity.
	The assertions concerning the integrals follow from these bounds and a change of integration variable.
\end{proof}

\begin{proposition}[Radial barrier functions]\label{prop:radial-barrier}
	Let $a,\beta>0$, and let $g\in C^\infty([a,\infty))$ be positive and nondecreasing. Set
	\begin{equation}\label{eq:R-definition}
		L=\int_a^\infty\frac{\,\mathrm{d}t}{g(t)}\in(0,+\infty],\quad R=\left(\frac{2L}{\beta}\right)^{\frac{1}{2}}.
	\end{equation}
	There is a unique smooth function $\phi:[0,R)\to[a,\infty)$ determined by
	\begin{equation}\label{eq:implicit-phi}
		G(\phi(r)):=	\int_a^{\phi(r)}\frac{\,\mathrm{d}t}{g(t)}=\frac{\beta r^2}{2},\quad 0\leq r<R.
	\end{equation}
	The function $v(x)=\phi(|x|)$ is smooth and strictly convex in $B_R$, with $v(0)=a$, and satisfies
	\begin{equation}\label{eq:barrier-two-sided}
		\beta c_{k,l}g(v)\leq H_{k,l}(D^2v)<\beta C_{k,l}g(v)\quad\text{in }B_R.
	\end{equation}
	If $L<\infty$, then $v(x)\to\infty$ as $|x|\to R^-$.
\end{proposition}
\begin{proof}
	Since $g > 0$, the function $G$ is smooth and strictly increasing from $[a,\infty)$ onto $[0,L)$. Therefore, its inverse determines $\phi$ uniquely. Differentiating the identity for $\phi$ gives
	\begin{equation}\label{eq:first-order-profile}
		\phi'=\beta r g(\phi),\quad \frac{\phi'}r=\beta g(\phi),\quad \phi''=\beta g(\phi)+\beta^2r^2g(\phi)g'(\phi)\geq\frac{\phi'}r>0.
	\end{equation}
	Thus $v$ is strictly convex. Since $\phi$ is a smooth function of $r^2$, $v$ is smooth at the origin as well, with $D^2v(0)=\beta g(a)I$. Lemma \ref{lem:radial-quotient} gives \eqref{eq:barrier-two-sided} for $r>0$. At the origin, the quotient equals $\beta c_{k,l}g(a)$, which is less than $\beta C_{k,l}g(a)$. If $L<\infty$, the defining integral tends to $L$ as $r\to R^-$, and hence $\phi(r)\to\infty$.
\end{proof}

\begin{lemma}[Comparison principle]\label{lem:comparison}
	Assume \eqref{eq:f-assumptions}. Let $\Omega\subset\mathbb{R}^n$ be a bounded domain, let $u$ be finite, positive and upper semicontinuous on $\overline\Omega$, and let $v\in C^2(\Omega)\cap C(\overline\Omega)$ be positive and $k$-admissible in $\Omega$. Suppose that $u$ is a $k$-admissible viscosity subsolution and $v$ a classical supersolution, with
	\begin{equation}\label{eq:comparison-hypotheses}
		H_{k,l}(D^2u)\geq f(u),\quad H_{k,l}(D^2v)\leq f(v)\quad\text{in }\Omega,\quad u\leq v\quad\text{on }\partial\Omega.
	\end{equation}
	Then $u\leq v$ in $\Omega$.
\end{lemma}
\begin{proof}
	Set $M=\max_{\overline\Omega}v$. For $0<\varepsilon<1$, define $v_\varepsilon=(1-\varepsilon)v+\varepsilon M$. Then $v_\varepsilon\geq v$ and $D^2v_\varepsilon=(1-\varepsilon)D^2v$ is $k$-admissible. Suppose that $u-v_\varepsilon$ has a positive maximum $a_\varepsilon$. The boundary inequality implies that it is attained at an interior point $x_\varepsilon$, where $v_\varepsilon+a_\varepsilon$ touches $u$ from above. The viscosity inequality, the homogeneity of the operator and the monotonicity of $f$ give
	$$
	\begin{aligned}
		f(u(x_\varepsilon))
		&\leq H_{k,l}(D^2v_\varepsilon(x_\varepsilon))=(1-\varepsilon)H_{k,l}(D^2v(x_\varepsilon))\leq(1-\varepsilon)f(v(x_\varepsilon))\\
		&<f(v(x_\varepsilon))\leq f(u(x_\varepsilon)),
	\end{aligned}
	$$
	a contradiction. Hence $u\leq v_\varepsilon$, and letting $\varepsilon\to0^+$ proves the assertion.
\end{proof}

\section{Proof of the main theorem}
\begin{proof}[Proof of Theorem \ref{thm:main}]
	To prove sufficiency, suppose that \eqref{eq:reciprocal} holds. Fix $a>0$, and let $f^+$ be the upper approximation from Lemma \ref{lem:regularization}. Then $\int_a^\infty \mathrm{d}t/f^+(t)=\infty$. Apply Proposition \ref{prop:radial-barrier} with $g=f^+$ and $\beta=c_{k,l}^{-1}$. This gives a smooth, radial, strictly convex function $u$ on $\mathbb{R}^n$ satisfying $u(0)=a$. Moreover,
	$$
	H_{k,l}(D^2u)\geq\beta c_{k,l}f^+(u)=f^+(u)\geq f(u).
	$$
	Thus $u$ is also a viscosity solution of \eqref{eq:main-inequality}.
	
	To prove necessity, suppose that a positive entire $k$-admissible viscosity solution $u$ of \eqref{eq:main-inequality} exists and that
	\begin{equation}\label{eq:reciprocal-fails}
		\int_1^\infty\frac{\,\mathrm{d}t}{f(t)}<\infty.
	\end{equation}
	Choose $0<a<u(0)$, $0<\delta<a$, and let $f^-$ be given by Lemma \ref{lem:regularization}. Then $\int_a^\infty \mathrm{d}t/f^-(t)<\infty$. Applying Proposition \ref{prop:radial-barrier} with $g=f^-$ and $\beta=(2C_{k,l})^{-1}$, we obtain a smooth strictly convex function $v$ in a finite ball $B_R$, with $v(0)=a$, $v(x)\to\infty$ as $|x|\to R^-$, and
	\begin{equation}\label{eq:strict-supersolution}
		H_{k,l}(D^2v)<\frac12 f^-(v)\leq\frac12 f(v)<f(v)\quad\text{in }B_R.
	\end{equation}
	Since $u$ is finite and upper semicontinuous on $\mathbb{R}^n$, it is bounded above on $\overline B_R$. Thus there exists $\rho\in(0,R)$ such that $u<v$ on $\partial B_\rho$. Lemma \ref{lem:comparison} gives $u\leq v$ in $B_\rho$. In particular, $u(0)\leq v(0)=a$, a contradiction. This proves necessity.
\end{proof}

\section{Examples and comparison with the \texorpdfstring{$k$}{k}-Hessian condition}
In this section, we give some examples to illustrate our main result and its relation to the $k$-Hessian condition. Table \ref{tab:growth-comparison} compares the parameter ranges for positive entire admissible solvability given by Theorem \ref{thm:main} and the $k$-Hessian condition \eqref{eq:Hessian-KO}. All nonlinearities are defined for $t>0$ and extended by zero for $t\leq0$.

\begin{table}[htbp]
	\centering
	\caption{Parameter ranges for positive entire admissible solvability.}
	\label{tab:growth-comparison}
	\renewcommand{\arraystretch}{1.15}
	\begin{tabular}{lcc}
		\hline
		$f(t)$ ($t>0$) & Hessian quotient inequality \eqref{eq:main-inequality}  & $k$-Hessian inequality \eqref{eq:k-Hessian-inequality} \\
		\hline
		$t^p,\quad p>0$ & $0<p\leq1$ & $0<p\leq1$\\
		$e^{\gamma t}-1,\quad\gamma>0$ & No solution & No solution\\
		$t[\log(e+t)]^\alpha,\quad\alpha\geq0$ & $0\leq\alpha\leq1$ & $0\leq\alpha\leq1+\frac1k$\\
		\hline
	\end{tabular}
\end{table}

The two conditions give the same ranges for power and exponential growth but differ in the logarithmic case. Indeed,
$$
\int_0^t s^k[\log(e+s)]^{\alpha k}\,\mathrm{d}s\sim\frac{t^{k+1}(\log t)^{\alpha k}}{k+1}\quad\text{as }t\to\infty.
$$
Thus, the reciprocal integral in Theorem \ref{thm:main} diverges exactly when $\alpha\leq1$, whereas \eqref{eq:Hessian-KO} holds exactly when $\alpha\leq1+\frac1k$. The range $1<\alpha\leq1+\frac1k$ therefore distinguishes the two conditions for every $k\geq2$.

For the unnormalized inequality $\sigma_k(D^2u)/\sigma_l(D^2u)\geq u^p$ with $p>0$, Theorem \ref{thm:main}, applied to $f(t)=t^{p/(k-l)}$ for $t>0$ and $f(t)=0$ for $t\leq0$, gives the range $0<p\leq k-l$ for positive entire admissible solvability. The exponential nonexistence result also holds for $H_{k,l}(D^2u)\geq e^{\gamma u}$ with $\gamma>0$, since this inequality implies $H_{k,l}(D^2u)\geq e^{\gamma u}-1$.

\section*{Acknowledgements}
F. Jiang was supported by the National Natural Science Foundation of China (Grant No.\ 12271093) and the Jiangsu Provincial Scientific Research Center of Applied Mathematics (Grant No.\ BK20233002).

\end{document}